\documentclass[10pt]{amsart}
\usepackage{amssymb,amstext,amsmath,amscd,amsthm,amsfonts,enumerate,latexsym,stmaryrd,multicol,geometry,graphicx,mathrsfs,bm}
\usepackage[usenames]{color}
\usepackage[all]{xy}
\newtheorem{thm}{Theorem}[section]
\newtheorem{lem}[thm]{Lemma}
\newtheorem{prop}[thm]{Proposition}
\newtheorem{cor}[thm]{Corollary}
\theoremstyle{definition}
\newtheorem{dfn}[thm]{Definition}
\newtheorem{ques}[thm]{Question}

\newtheorem{rem}[thm]{Remark}
\newtheorem{conj}[thm]{Conjecture}
\newtheorem{ex}[thm]{Example}

\theoremstyle{remark}

\newtheorem*{claim*}{Claim}
\newtheorem*{ac}{Acknowledgments}
\newtheorem*{conv}{Convention}

\numberwithin{equation}{thm}
\def\A{\mathcal{A}}
\def\add{\operatorname{\mathsf{add}}}
\def\ann{\operatorname{ann}}

\let\cedilla\c
\def\c{\operatorname{\mathsf{C}}}
\def\C{\mathcal{C}}

\def\CC{\mathbb{C}}

\def\cm{\mathsf{CM}}
\def\codim{\operatorname{codim}}
\def\CM{\underline{\cm}}

\def\cx{\operatorname{cx}}

\def\db{\operatorname{\mathsf{D^b}}}
\def\depth{\operatorname{depth}}
\def\dim{\operatorname{dim}}
\def\ds{\operatorname{\mathsf{D_{sg}}}}
\def\dsw#1{\operatorname{\mathsf{D}}\nolimits_{\mathsf{sg}}^{#1}}
\def\E{\mathrm{E}}

\def\End{\operatorname{End}}
\def\Ext{\operatorname{Ext}}

\def\ge{\geqslant}

\def\height{\operatorname{ht}}
\def\hom{\operatorname{Hom}}

\def\image{\operatorname{Im}}

\def\le{\leqslant}

\def\Lotimes{\otimes^{\mathbf{L}}}
\def\m{\mathfrak{m}}

\def\mod{\operatorname{\mathsf{mod}}}
\def\Mod{\operatorname{\mathsf{Mod}}}
\def\n{\mathfrak{n}}
\def\nf{\operatorname{NF}}
\def\p{\mathfrak{p}}

\def\pd{\operatorname{pd}}
\def\perf{\operatorname{\mathsf{perf}}}
\def\proj{\operatorname{\mathsf{proj}}}

\def\rad{\operatorname{rad}}
\def\radius{\operatorname{radius}}
\def\rank{\operatorname{rank}}

\def\res{\operatorname{\mathsf{res}}}
\def\Rhom{\mathbf{R}\!\operatorname{Hom}}

\def\sing{\operatorname{Sing}}
\def\size{\operatorname{size}}
\def\soc{\operatorname{soc}}
\def\spec{\operatorname{Spec}}
\def\sup{\operatorname{sup}}
\def\supp{\operatorname{Supp}}
\def\syz{\Omega}

\def\T{\mathcal{T}}
\def\thick{\operatorname{\mathsf{thick}}}
\def\Tor{\operatorname{Tor}}

\def\V{\mathrm{V}}
\def\X{\mathcal{X}}
\def\Y{\mathcal{Y}}

\def\ZZ{\mathbb{Z}}
\begin{document}
\title[Strong generation of subcategories in module and singularity categories]{Strong generation of subcategories in module and singularity categories over local rings} 
\author{Yuki Mifune}
\address[Mifune]{Graduate School of Mathematics, Nagoya University, Furocho, Chikusaku, Nagoya 464-8602, Japan}
\email{yuki.mifune.c9@math.nagoya-u.ac.jp}
\begin{abstract}
Let $R$ be a commutative noetherian local ring. We study whether a nonzero proper thick subcategory of the singularity category $\operatorname{\mathsf{D_{sg}}}(R)$ can be strongly generated. When $R$ is Cohen--Macaulay, we also ask whether a resolving subcategory $\mathcal X$ of $\operatorname{\mathsf{mod}} R$ with $\operatorname{\mathsf{add}} R\subsetneq\mathcal X\subsetneq\mathsf{CM}(R)$ can have finite dimension in the sense of Dao--Takahashi. Using approximation theory and the annihilation of Koszul objects in triangulated categories, we show that such subcategories of finite dimension do not exist over henselian complete intersections or locally dominant rings. We also relate the existence of resolving subcategories of finite radius not contained in $\mathsf{CM}(R)$ to failures of depth inequalities for Tor-independent modules. As an application, we construct counterexamples to a conjecture of Dao and Takahashi, including one over a one-dimensional complete Gorenstein local ring with coefficient field $\mathbb{C}$.
\end{abstract}
\maketitle
\section{Introduction}
The notion of strong generation of triangulated categories was introduced by Bondal--Van den Bergh \cite{BV}.
Building on their work, Rouquier \cite{Rou} introduced a dimension that measures the number of cones needed to build the whole category out of a single object, allowing shifts, finite direct sums and direct summands.

Oppermann--\v{S}\v{t}ov\'{\i}\v{c}ek investigated whether strong generation is inherited by thick subcategories.
They showed in \cite[Theorem 2(1)]{OS2012} that, for a module-finite algebra $\Lambda$ over a commutative noetherian ring, no proper thick subcategory of $\db(\mod\Lambda)$ containing $\perf\Lambda$ is strongly generated.
Lank--Olander \cite{LO2025} generalized this result to triangulated categories with bounded $t$-structures.
In a different direction, Elagin--Lunts \cite[Theorem 1]{EL2018} showed that, for a commutative noetherian ring $R$ with connected spectrum, every nonzero strongly generated thick subcategory of $\db(\mod R)$ is the whole category.

Let $(R,\m,k)$ be a commutative noetherian local ring.
We study analogous questions for the singularity category $\ds(R)$ and the category $\cm(R)$ of maximal Cohen--Macaulay $R$-modules.
We first consider the following question.
\begin{ques}\label{q1}
Let $R$ be a commutative noetherian local ring.
Let $\X$ be a nonzero thick subcategory of $\ds(R)$ with $\dim\X<\infty$.
Does it follow that $\X=\ds(R)$?
\end{ques}
\noindent
Dao--Takahashi \cite[Corollary 7.4]{DT2015a} gave an affirmative answer to Question \ref{q1} for local hypersurfaces.
They also obtained an affirmative answer for tame thick subcategories over Gorenstein local rings \cite[Theorem 7.1(2)]{DT2015a} (see \cite[Definition 4.8]{MT2020} for the notion of tameness).
It follows from Steen--Stevenson \cite[Section 5.2]{SS2015} that, for a finite $p$-group $G$ and a field $k$ of characteristic $p$, every strongly generated thick subcategory of $\ds(kG)$ is either zero or the whole category.
Related studies on the dimensions of thick subcategories of singularity categories can be found in \cite{AIOT2019,BSTT}.

As analogues of the dimension of a triangulated category, Dao--Takahashi \cite{DT2014,DT2015a} introduced the notions of dimension, radius, rank and size of a subcategory of $\mod R$.
These invariants measure the number of extensions required to build the objects of a subcategory from a single module.
While dimension and radius allow the use of syzygies, rank and size do not.
The finiteness of these invariants has been investigated in \cite{DeT2022,M1,M2,ST2021,ShimT2020}.
For related studies on strong generation in module categories, we refer the reader to \cite{DKLO2025,DLT2025,DLMO2026,IT2016}.
In this context, we consider the following question.
\begin{ques}\label{q2}
Let $R$ be a Cohen--Macaulay local ring and let $\X$ be a resolving subcategory of $\mod R$ with $\add R\subsetneq\X\subseteq\cm(R)$.
\begin{enumerate}[\rm(1)]
\item\label{q2_dim} If $\dim\X<\infty$, does it follow that $\X=\cm(R)$?
\item\label{q2_rank} If $\rank\X<\infty$, does it follow that $\X=\cm(R)$?
\end{enumerate}
\end{ques}
\noindent
It follows from Proposition \ref{q1toq2} that an affirmative answer to Question \ref{q1} implies an affirmative answer to Question \ref{q2}(\ref{q2_dim}).
Since the dimension of a resolving subcategory is at most its rank, an affirmative answer to Question \ref{q2}(\ref{q2_dim}) implies an affirmative answer to Question \ref{q2}(\ref{q2_rank}).
The following theorem provides classes of local rings for which the above questions have affirmative answers.
\begin{thm}[Corollaries \ref{q2q3}, \ref{q1_ci}(2) and \ref{locallydom}]\label{int1}
The following hold.
\begin{enumerate}[\rm(1)]
\item
If $R$ is henselian, then Question \ref{q2}(\ref{q2_rank}) has an affirmative answer.
\item
If $R$ is a henselian complete intersection, then Questions \ref{q1} and \ref{q2}(\ref{q2_dim}) have affirmative answers.
\item
If $R$ is locally dominant, then Questions \ref{q1} and \ref{q2}(\ref{q2_dim}) have affirmative answers.
\end{enumerate}
\end{thm}
\noindent
The notion of a dominant local ring was introduced by Takahashi \cite{T2023}.
Recall that $R$ is called {\em dominant} if $k\in\thick_{\ds(R)}X$ for every nonzero object $X\in\ds(R)$.
We say that $R$ is {\em locally dominant} if $R_{\p}$ is dominant for every $\p\in\spec R$.
The class of dominant local rings contains Golod rings, Burch rings, quasi-fiber product rings and Cohen--Macaulay local rings of finite CM type.
For these and other examples of dominant local rings, see \cite{K2026,KM2026,KT2026,MT2026,T2026}.
In the proofs of Theorem \ref{int1}(1) and (2), we use approximation theory to show that the relevant resolving subcategories are contravariantly finite under the respective finiteness assumptions on rank and dimension.
To prove Theorem \ref{int1}(3), we extend a result of Dao--Takahashi \cite[Theorem 7.1(2)]{DT2015a} on the dimensions of tame thick subcategories from Gorenstein local rings to arbitrary noetherian local rings; see Theorem \ref{tame}.

Question \ref{q2} assumes that $\X$ is contained in $\cm(R)$.
Dao--Takahashi \cite{DT2014} asked whether this containment follows from the finiteness of the radius.
\begin{conj}[{\cite[Conjecture 3.1]{DT2014}}]\label{conj_dt}
Let $R$ be a Cohen--Macaulay local ring and let $\X$ be a resolving subcategory of $\mod R$.
If $\radius\X<\infty$, then $\X\subseteq\cm(R)$.
\end{conj}
\noindent
The conjecture was first proved for local complete intersections \cite[Corollary 3.4(1)]{DT2014}.
For further partial affirmative results, see \cite{DT2014,M1,ST2021}.

The depth formula for Tor-independent modules has been extensively studied; see \cite{CJ2015,HW1994,KLOT,KLS2025}.
Recall from \cite[Definition 2.7(1)]{KLS2025} that a local ring $R$ satisfies $(\mathbf{ldep})$ if $\depth_R(M\otimes_RN)+\depth R\ge\depth_RM+\depth_RN$ for all nonzero $M,N\in\mod R$ with $\Tor_{>0}^R(M,N)=0$.
For a Cohen--Macaulay local ring $R$ of positive dimension, $(\mathbf{ldep})$ is equivalent to the uniform Auslander condition with bound $\dim R$ \cite[Theorem 4.4]{KLS2025}.
For Gorenstein local rings, the uniform Auslander condition and the Dao--Takahashi conjecture are among the conditions compared in \cite[Question 6.3]{DT2014}.
We use the failure of $(\mathbf{ldep})$ to construct counterexamples to Conjecture \ref{conj_dt}.
\begin{thm}[Corollaries \ref{dt_ldep} and \ref{count_dt}]
Let $S$ be a one-dimensional excellent Cohen--Macaulay local ring with a canonical module and let $t$ be a parameter of $S$.
Then the following are equivalent.
\begin{enumerate}[\rm(1)]
\item
The ring $S$ does not satisfy $(\mathbf{ldep})$.
\item
There exists a nonzero $W\in\mod(S/tS)$ such that, for $R=S\ltimes\syz_SW$, the subcategory $\X=\{X\in\mod R\mid X\Lotimes_RS\in\cm(S)\}$ is a resolving subcategory of $\mod R$ of finite radius that is not contained in $\cm(R)$.
\end{enumerate}
Moreover, there exists a one-dimensional complete Gorenstein local ring $R$ with coefficient field $\CC$ for which Conjecture \ref{conj_dt} fails.
\end{thm}
\noindent
Proposition \ref{dt_idealization} is the key to constructing these counterexamples.
Starting from an artinian Gorenstein ring of Jorgensen--\cedilla{S}ega \cite[Section 2]{JS2004}, we obtain the Gorenstein counterexample by two successive idealizations.
The first of these idealizations also yields a complete generically Gorenstein local ring that fails the totally acyclic condition, giving an affirmative answer to a question of Lyle \cite[Remark 2.5]{Lyle2026} (see Remark \ref{rmk_tr}).

The organization of this paper is the following.
In Section 2, we study right approximations by syzygies and extensions.
In Section 3, we apply these results to resolving subcategories and compare their dimensions with the Rouquier dimensions of their Spanier--Whitehead categories over complete intersections.
In Section 4, we study tame thick subcategories of singularity categories and obtain affirmative answers to our questions for locally dominant rings.
In Section 5, we relate the Dao--Takahashi conjecture to a depth inequality for Tor-independent modules and construct counterexamples in dimension one.
\begin{conv}
All categories are assumed to be locally small and all subcategories are assumed to be strictly full.
For a commutative noetherian ring $R$, we denote by $\db(R)$ the bounded derived category of $\mod R$.
We denote by $\ds(R)=\db(R)/\perf R$ its singularity category, where $\perf R$ is the (full) subcategory of perfect complexes.
Over a local ring, we take syzygies in minimal free resolutions unless otherwise specified.
\end{conv}
\section{Approximations by syzygies and extensions}
In this section, we study when an object $M$ of an abelian category $\A$ with enough projectives admits a right $[G]_1$-approximation for a given object $G\in\A$.
We begin by recalling the rank, size, radius and dimension of subcategories of abelian categories \cite{DT2014,DT2015a}.
We also recall the definition of Rouquier dimension for triangulated categories \cite{Rou}.
\begin{dfn}\label{def_ball}
\begin{enumerate}[\rm(1)]
\item
Let $\C$ be an additive category.
For a subcategory $\X$ of $\C$, we denote by $\add_{\C}\X$ the subcategory of direct summands of finite direct sums of objects of $\X$.
We omit the subscript $\C$ when the ambient category is clear and write $\add G$ for $\add\{G\}$.
\item
Let $\A$ be an abelian category.
For subcategories $\X$ and $\Y$ of $\A$, we denote by $\X\ast\Y$ the subcategory of objects $M$ admitting an exact sequence $0\to X\to M\to Y\to0$ with $X\in\X$ and $Y\in\Y$.
For a subcategory $\X$ of $\A$, set $|\X|_1=\add_{\A}\X$ and $|\X|_n=\add_{\A}(|\X|_{n-1}\ast|\X|_1)$ for $n\ge2$.
If $\A$ has enough projectives, set $[\X]_1=\add_{\A}(\proj\A\cup\{\syz^iX\mid X\in\X,\ i\ge0\})$ and $[\X]_n=\add_{\A}([\X]_{n-1}\ast[\X]_1)$ for $n\ge2$, where $\syz^iX$ is the $i$th syzygy of $X$ in a chosen projective resolution and $\syz^0X=X$.
When $\X=\{G\}$, we write $|G|_n$ and $[G]_n$ for $|\X|_n$ and $[\X]_n$, respectively.
We write $|\X|_n^R$ for $|\X|_n$ computed in $\mod R$ when the ambient category needs to be specified.
The {\em rank} of $\X$, denoted by $\rank\X$, is the infimum of the integers $n\ge0$ such that $\X=|G|_{n+1}$ for some $G\in\X$.
The {\em size} of $\X$, denoted by $\size\X$, is the infimum of the integers $n\ge0$ such that $\X\subseteq|G|_{n+1}$ for some $G\in\A$.
When $\A$ has enough projectives, the {\em radius} of $\X$, denoted by $\radius\X$, is the infimum of the integers $n\ge0$ such that $\X\subseteq[G]_{n+1}$ for some $G\in\A$.
The {\em dimension} of $\X$, denoted by $\dim\X$, is the infimum of the integers $n\ge0$ such that $\X=[G]_{n+1}$ for some $G\in\X$.
\item
Let $\T$ be a triangulated category.
For subcategories $\X$ and $\Y$ of $\T$, we denote by $\X\ast\Y$ the subcategory of objects $M$ admitting an exact triangle $X\to M\to Y\to X[1]$ with $X\in\X$ and $Y\in\Y$.
For a subcategory $\X$ of $\T$, set $\langle\X\rangle_1=\add_{\T}\{X[i]\mid X\in\X,\ i\in\ZZ\}$ and $\langle\X\rangle_n=\add_{\T}(\langle\X\rangle_{n-1}\ast\langle\X\rangle_1)$ for $n\ge2$.
When $\X=\{G\}$, we write $\langle G\rangle_n$ for $\langle\X\rangle_n$.
The {\em Rouquier dimension} of $\T$, denoted by $\dim\T$, is the infimum of the integers $n\ge0$ such that $\T=\langle G\rangle_{n+1}$ for some $G\in\T$.
\end{enumerate}
\end{dfn}
\begin{rem}\label{rem_ball}
\begin{enumerate}[\rm(1)]
\item
For every $n\ge1$, one has $[\X]_n=|[\X]_1|_n$ in an abelian category with enough projectives.
The subcategory $[\X]_n$ is closed under syzygies.
\item
For all $a,b\ge1$, one has $\add(|\X|_a\ast|\X|_b)=|\X|_{a+b}$, and the analogous equalities hold for $[\X]_n$ and $\langle\X\rangle_n$; see \cite[Section 5]{DT2014} and \cite[Remark 3.2]{DT2015a}.
Consequently, if $H\in|G|_b$ for some $b\ge1$, then $|H|_a\subseteq|G|_{ab}$ for every $a\ge1$.
The same implication holds for $[{-}]_n$ and $\langle{-}\rangle_n$.
\item
If $R$ is an excellent Cohen--Macaulay local ring with a canonical module, then one has $\radius\cm(R)\le\rank\cm(R)<\infty$ by \cite[Corollary 3.12]{DLT2025} and \cite[Proof of Corollary 5.9 and Proposition 5.10(1)]{DT2014}.
\end{enumerate}
\end{rem}
We recall the notion of a right approximation.
\begin{dfn}\label{def_appr}
Let $\C$ be an additive category and let $\X$ be a subcategory of $\C$.
A morphism $f:X\to C$ in $\C$ is called a {\em right $\X$-approximation} of $C$ if $X\in\X$ and the map $\hom_\C(X',f):\hom_\C(X',X)\to\hom_\C(X',C)$ is surjective for every $X'\in\X$.
The subcategory $\X$ is said to be {\em contravariantly finite} in $\C$ if every object of $\C$ admits a right $\X$-approximation.
\end{dfn}
\begin{rem}\label{rmk_appr}
\begin{enumerate}[\rm(1)]
\item 
Let $\C$ be an $R$-linear additive category and let $G\in\C$. 
If $\hom_\C(G,X)$ is a finitely generated $R$-module for every $X\in\C$, then $\add G$ is contravariantly finite in $\C$.
\item
Let $\X$ be a subcategory of an additive category $\C$.
A morphism $f\colon X\to C$ with $X\in\X$ is a right $\X$-approximation of $C$ if and only if it is a right $\add\X$-approximation of $C$.
\item 
If $R$ is a Cohen--Macaulay local ring with a canonical module, then $\cm(R)$ is contravariantly finite in $\mod R$ by \cite{AB1989}.
\end{enumerate}
\end{rem}
For an abelian category $\A$ with enough projectives and an object $G\in\A$, set $\E=\Ext_{\A}^*(G,G)$.
We regard the objects of $\A$ as complexes concentrated in degree zero and use the natural isomorphism $\Ext_{\A}^i(G,M)\cong\hom_{\db(\A)}(G,M[i])$ for $i\ge0$.
The Yoneda product of $a\in\Ext_{\A}^i(G,G)$ and $b\in\Ext_{\A}^j(G,G)$ is given by $ab=a[j]\circ b$ in $\db(\A)$.
This multiplication makes $\E$ a graded ring, called the {\em Yoneda algebra} of $G$.
We denote by $\Mod^{\ZZ}\E$ the category of graded right $\E$-modules and by $\mod^{\ZZ}\E$ its subcategory of finitely generated graded right $\E$-modules.
For each $M\in\A$, the same composition gives $\Ext_{\A}^*(G,M)$ a graded right $\E$-module structure with $xb=x[j]\circ b$ for $x\in\Ext_{\A}^i(G,M)$.
By associativity of composition in $\db(\A)$, $\Ext_{\A}^*(G,u)$ is right $\E$-linear for every morphism $u\colon M\to N$ in $\A$.
Thus $\Ext_{\A}^*(G,-)$ defines an additive functor $\A\to\Mod^{\ZZ}\E$.

Fix a projective resolution $\cdots\to P_1\to P_0\to G\to0$ of $G$.
Set $\delta^0=1_{\hom_{\A}(G,-)}$.
Dimension shifting yields a natural exact sequence of functors
\begin{equation}\label{homext}
\hom_{\A}(P_{n-1},-)\longrightarrow\hom_{\A}(\syz^nG,-)\xrightarrow{\delta^n}\Ext_{\A}^n(G,-)\longrightarrow0\qquad(n\ge1).
\end{equation}
The following lemma characterizes right $[G]_1$-approximations in terms of the surjectivity of the maps induced by $\Ext_{\A}^*(G,-)$.
\begin{lem}\label{contrfin}
Let $\A$ be an abelian category with enough projectives, and let $G,M\in\A$. 
For a morphism $f\colon X\to M$ with $X\in[G]_1$, the following are equivalent.
\begin{enumerate}[\rm(1)]
\item 
The morphism $f$ is a right $[G]_1$-approximation of $M$.
\item 
Both $f$ and $\Ext_{\A}^*(G,f)$ are epimorphisms.
\end{enumerate}
\end{lem}
\begin{proof}
We may assume that $f$ is an epimorphism.
For each $n\ge1$, the naturality of the exact sequence \eqref{homext} yields an exact sequence
\[
\operatorname{Coker}\hom_{\A}(P_{n-1},f)\longrightarrow\operatorname{Coker}\hom_{\A}(\syz^nG,f)\longrightarrow\operatorname{Coker}\Ext_{\A}^n(G,f)\longrightarrow0.
\]
Since $P_{n-1}$ is projective, the first term vanishes. 
Hence $\operatorname{Coker}\hom_{\A}(\syz^nG,f)\cong\operatorname{Coker}\Ext_{\A}^n(G,f)$ for all $n\ge0$.
Moreover, $\hom_{\A}(P,f)$ is an epimorphism for all $P\in\proj\A$. 
It follows that $f$ is a right $[G]_1$-approximation if and only if $\Ext_{\A}^*(G,f)$ is an epimorphism.
\end{proof}
The following proposition gives a sufficient condition for the existence of right $[G]_1$-approximations in terms of Ext modules that are finitely generated as right modules over the Yoneda algebra.
\begin{prop}\label{fg_contrfin}
Let $\A$ be an abelian category with enough projectives and let $G,M\in\A$. 
If $\Ext_{\A}^*(G,M)\in\mod^{\ZZ}\E$, then $M$ admits a right $[G]_1$-approximation.
\end{prop}
\begin{proof}
Choose homogeneous generators $x_1,\ldots,x_t$ of $\Ext_{\A}^*(G,M)$ as a right $\E$-module and set $a_j=\deg x_j \ge0$. 
By \eqref{homext} and the convention on $\delta^0$, we may choose $f_j\colon\syz^{a_j}G\to M$ with $\delta_M^{a_j}(f_j)=x_j$ for $1\le j\le t$.
Take an epimorphism $p\colon P\to M$ with $P\in\proj\A$. 
Set $X=P\oplus\bigoplus_{j=1}^t\syz^{a_j}G$ and let $f=(p,f_1,\ldots,f_t)\colon X\to M$. 
Then $X\in[G]_1$ and $f$ is an epimorphism.
Let $s_j\colon\syz^{a_j}G\to X$ be the canonical injection for each $j$.
The naturality of $\delta^{a_j}$ yields $\Ext_{\A}^{a_j}(G,f)(\delta_X^{a_j}(s_j))=\delta_M^{a_j}(f\circ s_j)=\delta_M^{a_j}(f_j)=x_j$.
Thus $x_j \in\image\Ext_{\A}^*(G,f)$ for all $1\le j\le t$.
This shows that $\Ext_{\A}^*(G,f)$ is surjective, and the assertion follows from Lemma \ref{contrfin}.
\end{proof}
Let $R$ be a commutative noetherian local ring and let $G\in\mod R$.
Set $\E=\Ext_R^*(G,G)$. 
By \cite[Theorem 4.9]{AGP1997}, if $\operatorname{CI-dim}_R G<\infty$, then $\Ext_R^*(G,M)$ is finitely generated over the $R$-subalgebra of $\E$ generated by its central elements of degree two for every $M\in\mod R$. 
In particular, $\Ext_R^*(G,M)\in\mod^{\ZZ}\E$ for every $M\in\mod R$. 
Hence Proposition \ref{fg_contrfin} yields the following.
\begin{cor}\label{ci_contrfin}
Let $R$ be a commutative noetherian local ring and let $G\in\mod R$ with $\operatorname{CI-dim}_R G<\infty$. 
Then $[G]_1$ is contravariantly finite in $\mod R$.
\end{cor}
By the dual of \cite[Theorem 1.3]{He2019}, the extension subcategory of two contravariantly finite subcategories of an extriangulated category with enough injectives is contravariantly finite.
Note that every triangulated category is an extriangulated category with enough injectives.
This yields the following lemma.
\begin{lem}\label{contr_he}
Let $R$ be a commutative noetherian ring and let $G\in\mod R$. 
The following hold.
\begin{enumerate}[\rm(1)]
\item 
For every $n\ge1$, the subcategory $|G|_n$ is contravariantly finite in $\mod R$.
\item 
Suppose that $R$ is a Cohen--Macaulay local ring with a canonical module and $G\in\cm(R)$. 
If $[G]_1$ is contravariantly finite in $\mod R$, then so is $[G]_n$ for every $n\ge1$.
\end{enumerate}
\end{lem}
\begin{proof}
We apply \cite[Theorem 1.3]{He2019} in $\db(R)^{\mathrm{op}}$ for (1) and in the exact category $\cm(R)^{\mathrm{op}}$ for (2).
\end{proof}
In the rest of this section, we consider the converse of Proposition \ref{fg_contrfin}.
Let $0\to X\to Y\to Z\to0$ be an exact sequence in $\A$ and let $\eta\in\Ext_{\A}^1(Z,X)$ be the corresponding extension class.
The connecting homomorphisms in the long exact sequence obtained by applying $\hom_{\A}(G,-)$ are given by left multiplication by $\eta$. 
Thus we have an exact sequence $\Ext_{\A}^i(G,Z)\xrightarrow{\eta\cdot-}\Ext_{\A}^{i+1}(G,X)\longrightarrow\Ext_{\A}^{i+1}(G,Y)$ for $i\ge0$.
This yields the following exact sequence in $\Mod^{\ZZ}\E$.
\begin{equation}\label{yonedaext}
\Ext_{\A}^*(G,Z)[-1]\xrightarrow{\eta\cdot-}\Ext_{\A}^*(G,X)\longrightarrow\Ext_{\A}^*(G,Y).
\end{equation}
\begin{prop}\label{contr_conv}
Let $\A$ be an abelian category with enough projectives and let $G\in\A$. 
Set $\E=\Ext_{\A}^*(G,G)$. 
The following are equivalent.
\begin{enumerate}[\rm(1)]
\item 
If $M\in\A$ admits a right $[G]_1$-approximation, then $\Ext_{\A}^*(G,M)\in\mod^{\ZZ}\E$.
\item 
One has $\Ext_{\A}^*(G,P),\Ext_{\A}^*(G,\syz^nG)\in\mod^{\ZZ}\E$ for all $P\in\proj\A$ and $n\ge0$.
\end{enumerate}
If $\Ext_{\A}^i(G,P)=0$ for all $P\in\proj\A$ and $i>0$, then the above conditions are also equivalent to the following.
\begin{enumerate}[\rm(1)]
\setcounter{enumi}{2}
\item 
One has $\hom_{\A}(G,P),\hom_{\A}(G,\syz^nG)\in\mod\E_0$ for all $P\in\proj\A$ and $n\ge0$.
\end{enumerate}
\end{prop}
\begin{proof}
The implication (1)$\Rightarrow$(2) is obvious, while (2)$\Rightarrow$(1) follows from Lemma \ref{contrfin} and the additivity of the functor $\Ext_{\A}^*(G,-)$.
Assume that $\Ext_{\A}^i(G,P)=0$ for all $P\in\proj\A$ and $i>0$.
The implication (2)$\Rightarrow$(3) follows from the fact that the degree-zero component of a finitely generated nonnegatively graded right $\E$-module is a finitely generated right $\E_0$-module.
(3)$\Rightarrow$(2): For every $P\in\proj\A$, we have $\Ext_{\A}^*(G,P)=\hom_{\A}(G,P)\in\mod\E_0\subseteq \mod^{\ZZ}\E$.
We show that $\Ext_{\A}^*(G,\syz^nG)\in\mod^{\ZZ}\E$ by induction on $n\ge0$. 
The case $n=0$ is clear.
Let $n\ge1$.
Applying \eqref{yonedaext} to the exact sequence $0\to\syz^nG\to P_{n-1}\to\syz^{n-1}G\to0$, we get the exact sequence $\Ext_{\A}^*(G,\syz^{n-1}G)[-1]\longrightarrow\Ext_{\A}^*(G,\syz^nG)\longrightarrow\Ext_{\A}^*(G,P_{n-1})$ in $\Mod^{\ZZ}\E$.
Since $\Ext_{\A}^*(G,P_{n-1})$ is concentrated in degree zero and $\hom_{\A}(G,\syz^nG)\to\hom_{\A}(G,P_{n-1})$ is injective, we obtain an exact sequence $\Ext_{\A}^*(G,\syz^{n-1}G)[-1]\longrightarrow\Ext_{\A}^*(G,\syz^nG)\longrightarrow\hom_{\A}(G,\syz^nG)\longrightarrow0$ in $\Mod^{\ZZ}\E$.
By the induction hypothesis and condition (3), we have $\Ext_{\A}^*(G,\syz^{n-1}G)[-1],\hom_{\A}(G,\syz^nG)\in\mod^{\ZZ}\E$.
Combining this with the fact that $\mod^{\ZZ}\E$ is closed under quotients and extensions, we obtain $\Ext_{\A}^*(G,\syz^nG)\in\mod^{\ZZ}\E$.
\end{proof}
The following is an immediate consequence of Propositions \ref{fg_contrfin} and \ref{contr_conv}.
\begin{cor}\label{contr_cor}
Let $R$ be a commutative noetherian ring and let $G\in\mod R$. 
Set $\E=\Ext_R^*(G,G)$ and assume that $\Ext_R^{>0}(G,R)=0$.
Then for every $M\in\mod R$ the following are equivalent.
\begin{enumerate}[\rm(1)]
\item 
The module $M$ admits a right $[G]_1$-approximation.
\item 
One has $\Ext_R^*(G,M)\in\mod^{\ZZ}\E$.
\end{enumerate}
\end{cor}
The following example shows that the assumption $\Ext_R^{>0}(G,R)=0$ in Corollary \ref{contr_cor} cannot be omitted.
\begin{ex}
Let $R=k[\![x,y]\!]/(x,y)^2$ and let $G=E_R(k)$ be the injective hull of $k$.
Then $\E=\Ext_R^*(G,G)\cong R$.
Note that $\dim_k(G/\m G)=\dim_k\soc R=2$ and $\ell_R(G)=\ell_R(R)=3$.
Hence there is an exact sequence $0\to\syz G\to R^{\oplus2}\to G\to0$ with $\syz G\subseteq\m R^{\oplus2}$.
Since $\m^2=0$ and $\ell_R(\syz G)=3$, we obtain $\syz G\cong k^{\oplus3}$.
As $R$ is not regular, we have $\pd_R G=\infty$, and hence $\Ext_R^i(G,k)\ne0$ for all $i\ge0$.
Thus $\Ext_R^*(G,\syz G)\cong\Ext_R^*(G,k)^{\oplus3}\notin\mod^{\ZZ}\E$.
On the other hand, $\syz G$ admits a right $[G]_1$-approximation.
\end{ex}
\section{Affirmative answers via approximations}
In this section, we investigate Questions \ref{q1} and \ref{q2} using approximation theory.
Recall that a subcategory of $\mod R$ is resolving if it contains all finitely generated projective $R$-modules and is closed under direct summands, extensions and kernels of epimorphisms between its objects; see \cite{AB,DT2014,T2011}.
We denote by $\res_R M$ the smallest resolving subcategory of $\mod R$ containing $M$.
Takahashi \cite[Theorem 1.2]{T2011} showed that every contravariantly finite resolving subcategory of $\mod R$ over a henselian Gorenstein local ring $R$ coincides with one of $\add R$, $\cm(R)$ and $\mod R$.
Mifune--Tanigawa \cite[Corollary 2.5]{MT2026} removed the Gorenstein assumption from this result.
Combining the latter result with Corollary \ref{ci_contrfin} and Lemma \ref{contr_he}, we obtain the following corollary.
\begin{cor}\label{q2q3}
The following hold.
\begin{enumerate}[\rm(1)]
\item
Question \ref{q2}(\ref{q2_rank}) has an affirmative answer for every henselian local ring.
\item
Question \ref{q2}(\ref{q2_dim}) has an affirmative answer for every henselian local complete intersection.
\end{enumerate}
\end{cor}
We next use Corollary \ref{q2q3}(2) to study Question \ref{q1} for local complete intersections.
Under Buchweitz's equivalence \cite{B}, positive shifts in $\ds(R)$ correspond to cosyzygies in $\cm(R)$.
The following proposition gives a uniform bound on the number of extensions needed to obtain the positive shifts of an object in $\ds(R)$ from its nonpositive shifts, up to additive closure.
\begin{prop}\label{cosyz_ci}
Let $R$ be a local complete intersection and let $M\in\cm(R)$.
Set $c=\operatorname{cx}_R M$. 
Then one has $\syz^{-n}M\in[M]_{2^{c+1}-1}$ for every $n\ge0$.
\end{prop}
\begin{proof}
We proceed by induction on $c$. 
If $c=0$, then $M\in\add R$ and the assertion is clear. 
Suppose that $c>0$. Since $\operatorname{CI-dim}_R M=0<\infty$, it follows from \cite[Proposition 2.2(i)]{Bergh2007} that there exists an element $\eta\in\Ext_R^q(M,M)$ with $q>0$ such that the corresponding exact sequence $0\longrightarrow M\longrightarrow K_\eta\longrightarrow\syz^{q-1}M\longrightarrow0$ satisfies $\operatorname{cx}_R K_\eta<c$.
Fix an integer $n\ge0$ and take an integer $t\ge1$ such that $tq-n\ge0$.
By \cite[Proposition 2.4(i)]{Bergh2007}, the element $\eta^t\in\Ext_R^{tq}(M,M)$ gives rise to an exact sequence $0\longrightarrow M\longrightarrow K_{\eta^t}\longrightarrow\syz^{tq-1}M\longrightarrow0$ such that $c'=\operatorname{cx}_R K_{\eta^t}<c$. 
Note that $K_{\eta^t}\in[M]_2\subseteq\cm(R)$.
We obtain an exact sequence $0\longrightarrow\syz^{tq}M\longrightarrow M\oplus R^{\oplus}\longrightarrow K_{\eta^t}\longrightarrow0$.
Taking $n$th cosyzygies, we get an exact sequence $0\longrightarrow\syz^{tq-n}M\longrightarrow\syz^{-n}M\oplus  R^{\oplus}\longrightarrow\syz^{-n}K_{\eta^t}\longrightarrow0$.
By the induction hypothesis, we have $\syz^{-n}K_{\eta^t}\in[K_{\eta^t}]_{2^{c'+1}-1}\subseteq[M]_{2^{c'+2}-2}$.
Combining this with $\syz^{tq-n}M\in[M]_1$ and the last exact sequence, we obtain $\syz^{-n}M\in[M]_{2^{c'+2}-1}\subseteq[M]_{2^{c+1}-1}$, as desired.
\end{proof}
We recall the Spanier--Whitehead category associated with a resolving subcategory $\X$ of $\mod R$; see \cite{BSTT} for details.
The stable category $\underline{\X}$ has a natural left triangulated structure.
We denote its stabilization by $\operatorname{SW}(\X)$ and call it the {\em Spanier--Whitehead category} of $\X$.
By \cite[Theorem 3.2]{BSTT}, we identify $\operatorname{SW}(\X)$ with the triangulated subcategory of $\ds(R)$ generated by the image of $\X$.
Since $\X$ is resolving, $\operatorname{SW}(\X)$ is a thick subcategory of $\ds(R)$ and $\operatorname{SW}(\X)=\langle\X\rangle_1$; see \cite[Lemma 5.2(3)]{BSTT}.
\begin{cor}\label{q1_ci}
Let $R$ be a local complete intersection.
The following hold.
\begin{enumerate}[\rm(1)]
\item
Let $\X$ be a resolving subcategory of $\mod R$ contained in $\cm(R)$.
Then we have
\[
\dim\X\le(2^{\operatorname{codim}R+1}-1)(\dim\operatorname{SW}(\X)+1)-1.
\]
\item
If $R$ is henselian, then Question \ref{q1} has an affirmative answer for $R$.
\end{enumerate}
\end{cor}
\begin{proof}
By Buchweitz's equivalence and \cite[Theorem 4.4(1)]{BSTT}, we identify $\ds(R)$ with $\CM(R)$ and $\operatorname{SW}(\X)$ with $\underline{\X}$ for every resolving subcategory $\X$ of $\mod R$ contained in $\cm(R)$.
(1) Set $n=\dim\operatorname{SW}(\X)$ and assume that $n<\infty$.
Take $M\in\X$ such that $\underline{\X}=\langle M\rangle_{n+1}$.
By \cite[Theorem 5.6]{AGP1997}, we have $\cx_R M\le\codim R$.
Hence Proposition \ref{cosyz_ci} yields $\syz^iM\in[M]_{2^{\codim R+1}-1}$ for all $i\in\ZZ$.
Since $\X$ is a Frobenius category with $\add R$ as its subcategory of projective-injective objects, we have $\X=|\add(\{R\}\cup\{\syz^iM\mid i\in\ZZ\})|_{n+1}^R$.
Hence $\X=[M]_{(2^{\codim R+1}-1)(n+1)}$, which yields the desired inequality.
(2) Let $\Y$ be a nonzero thick subcategory of $\CM(R)$ with $\dim\Y<\infty$.
Then $\Y=\underline{\X}$ for some resolving subcategory $\X$ of $\mod R$ with $\add R\subsetneq\X\subseteq\cm(R)$.
It follows from (1) that $\dim\X<\infty$.
Hence Corollary \ref{q2q3}(2) yields $\X=\cm(R)$, and thus $\Y=\CM(R)$.
\end{proof}
\begin{rem}
If the henselian assumption in \cite[Corollary 2.5]{MT2026} can be removed, then Question \ref{q2}(\ref{q2_rank}) has an affirmative answer for every noetherian local ring, and Questions \ref{q1} and \ref{q2}(\ref{q2_dim}) have affirmative answers for every local complete intersection.
\end{rem}
\section{Affirmative answers via dominance}
In this section, we give affirmative answers to Questions \ref{q1} and \ref{q2}(\ref{q2_dim}) for local rings whose localizations at all prime ideals are dominant.
We begin by reducing Question \ref{q2}(\ref{q2_dim}) to Question \ref{q1}.
We recall the notion of a dominant subcategory from \cite[Definition 4.1]{T2021}.
Let $\X$ be a subcategory of $\mod R$.
For $\p\in\spec R$, let $\kappa(\p)$ be the residue field of $R_{\p}$ and let $\X_{\p}$ be the subcategory of $\mod R_{\p}$ consisting of the localizations of objects of $\X$.
We say that $\X$ is {\em dominant} if for every $\p\in\spec R$ there exists an integer $n\ge0$ such that $\syz_{R_{\p}}^n\kappa(\p)\in\add\X_{\p}$.
The following is an immediate consequence of \cite[Proposition 5.1]{Chen2025}, \cite[Corollary 4.6]{T2021}, and \cite[Theorem 5.4]{BSTT}.
\begin{lem}\label{SW}
Let $\X$ be a resolving subcategory of $\mod R$.
The following hold.
\begin{enumerate}[\rm(1)]
\item
One has $\operatorname{SW}(\X)=\ds(R)$ if and only if $\X$ is dominant.
\item
One has $\dim\operatorname{SW}(\X)\le\dim\X$.
\end{enumerate}
\end{lem}
Combining Lemma \ref{SW} with the characterization of dominant resolving subcategories over Cohen--Macaulay rings in \cite[Corollary 4.7]{T2021}, we obtain the following.
\begin{prop}\label{q1toq2}
If Question \ref{q1} has an affirmative answer for $R$, then so does Question \ref{q2}(\ref{q2_dim}).
\end{prop}
We now return to Question \ref{q1}.
We begin with a basic observation on integrality and Jacobson radicals in filtered colimits.
\begin{lem}\label{limrad}
Let $R$ be a commutative ring and let $\{A_i\}_{i\in I}$ be a filtered direct system of module-finite $R$-algebras.
Then one has $(\rad R)(\varinjlim_{i\in I} A_i)\subseteq\rad(\varinjlim_{i\in I} A_i)$.
\end{lem}
\begin{proof}
Set $A=\varinjlim_{i\in I} A_i$ and let $\varphi\colon R\to A$ be the structure map.
Fix $a\in A$ and take $i\in I$ such that $a$ is represented by an element of $A_i$.
Since $A_i$ is module-finite over $R$, the inclusion $\varphi(R)\subseteq\varphi(R)[a]$ is an integral extension of commutative subrings of $A$.
As $\varphi(\rad R)\subseteq\rad\varphi(R)$, we have $\varphi(\rad R)\subseteq\rad(\varphi(R)[a])$ by \cite[Section 9, Lemma 2]{Mat}.
Thus $1-xa$ is a unit in $A$ for all $x\in\varphi(\rad R)$ and $a\in A$.
Therefore $\varphi(\rad R)\subseteq\rad A$, and the assertion follows.
\end{proof}
Let $R$ be a commutative noetherian ring.
Recall from \cite[Theorem 4.6]{Chen2025} that for every $M\in\mod R$ there is an isomorphism of $R$-algebras $\End_{\ds(R)}(M)\cong\varinjlim_{i\ge0}\underline{\End}_R(\syz^i M)$.
Since every $R$-algebra $\underline{\End}_R(\syz^i M)$ is module-finite, Lemma \ref{limrad} yields the following proposition.
\begin{prop}\label{raddsg}
Let $R$ be a commutative noetherian ring and let $X\in\ds(R)$.
Then one has $(\rad R)\End_{\ds(R)}(X)\subseteq\rad\End_{\ds(R)}(X)$.
\end{prop}
We recall the notion of an $R$-linear triangulated category and fix notation for annihilators, Koszul objects, localizations and supports.
\begin{dfn}\label{def_rlin}
Let $R$ be a commutative noetherian ring and let $\T$ be a triangulated category.
\begin{enumerate}[\rm(1)]
\item
We say that $\T$ is {\em $R$-linear} if it is $R$-linear as an additive category and its shift functor is $R$-linear.
Assume in the rest of the definition that $\T$ is $R$-linear.
\item
For $X\in\T$, set $\ann_R X=\ann_R\End_{\T}(X)=\{a\in R\mid a1_X=0\}$.
For a subcategory $\X$ of $\T$, set $\ann_R\X=\bigcap_{X\in\X}\ann_R X$.
\item
For $X\in\T$ and $a\in R$, a {\em Koszul object} $X/\!\!/a$ is a cone of $a1_X\colon X\to X$.
For a finite sequence $a_1,\ldots,a_n$ in $R$, we write $X/\!\!/(a_1,\ldots,a_n)$ for the result of applying this construction successively to $a_1,\ldots,a_n$ in that order.
The empty sequence gives $X$.
For an ideal $I$, we write $X/\!\!/I$ for a Koszul object with respect to a chosen sequence of generators of $I$.
\item
For $\p\in\spec R$, the {\em localization} $\T_{\p}$ is the Verdier quotient of $\T$ by the thick subcategory of objects $X$ such that $(\End_{\T}(X))_{\p}=0$.
We write $X_{\p}$ for the image of $X$ under the quotient functor $\T \to \T_{\p}$.
For a subcategory $\X$ of $\T$ and $\p\in\spec R$, we write $\X_{\p}$ for the essential image of $\X$ under the quotient functor $\T\to\T_{\p}$.
\item
For $X\in\T$, set $\supp X=\{\p\in\spec R\mid X_{\p}\ne0\}$. 
For a subcategory $\X$ of $\T$, set $\supp\X=\bigcup_{X\in\X}\supp X$.
For a subset $W$ of $\spec R$, we denote by $\supp_{\T}^{-1}(W)$ the subcategory of $\T$ consisting of objects $X$ with $\supp X\subseteq W$.
\end{enumerate}
\end{dfn}
\begin{rem}\label{rem_rlin}
Let $R$ be a commutative noetherian ring and let $\T$ be an $R$-linear triangulated category.
\begin{enumerate}[\rm(1)]
\item
For each $X\in\T$, one has $\supp X=\V(\ann_R X)$.
If $\dim\T<\infty$, then $\supp\T=\V(\ann_R\T)$ by \cite[Proposition 3.11]{Liu}.
\item
For $X\in\T$ and an ideal $I$ of $R$, the thick subcategory $\thick_{\T}(X/\!\!/I)$ is independent of the choice and order of the generators of $I$ \cite[Lemma 3.9]{BIK2015}.
\item
For $X\in\T$ and an ideal $I$ of $R$, one has $\supp(X/\!\!/I)\subseteq\supp X\cap\V(I)$ by \cite[3.7]{Liu}.
\item
Let $K(a_1,\ldots,a_n)$ be the Koszul complex on $a_1,\ldots,a_n$ in $R$.
For $X\in\db(R)$, one has $X/\!\!/(a_1,\ldots,a_n)\cong X\Lotimes_R K(a_1,\ldots,a_n)$ in $\db(R)$.
\item
The quotient functor $\T\to\T_{\p}$ induces a natural isomorphism $(\hom_{\T}(X,Y))_{\p}\cong\hom_{\T_{\p}}(X_{\p},Y_{\p})$ for $X,Y\in\T$; see \cite[Lemma 3.5]{BIK2015}.
\item
By \cite[Corollary 4.4]{Liu}, localization induces a triangle equivalence $\ds(R)_{\p}\simeq\ds(R_{\p})$.
Hence for $X\in\ds(R)$ one has $\supp X\subseteq\sing R$, where $\sing R=\{\p\in\spec R\mid R_{\p}\text{ is not regular}\}$ is the singular locus of $R$.
\end{enumerate}
\end{rem}
The following lemma shows how annihilation of the Koszul object allows us to reconstruct the original object as a direct summand.
\begin{lem}\label{koszulrad}
Let $\T$ be an $R$-linear triangulated category, let $X\in\T$, let $a\in R$, and let $n\ge0$ be an integer.
Suppose that $a1_X\in\rad\End_{\T}(X)$ and $a^n\in\ann_R(X/\!\!/a^{n+1})$.
Then $a^n\in\ann_R X$ and $X/\!\!/a^{n+1}\cong X\oplus X[1]$.
\end{lem}
\begin{proof}
Take an exact triangle $X\xrightarrow{a^{n+1}}X\xrightarrow{f}X/\!\!/a^{n+1}\longrightarrow X[1]$ in $\T$.
As $f\circ(a^n1_X)=a^nf=0$, there exists an endomorphism $g\in\End_{\T}(X)$ such that $a^n1_X=a^{n+1}g$.
Hence we have $a^n(1_X-ag)=0$.
Since $a1_X\in\rad\End_{\T}(X)$, the morphism $1_X-ag$ is an automorphism.
Hence $a^n1_X=0$.
In particular, $a^{n+1}1_X=0$, and thus the above triangle splits.
Thus we obtain $X/\!\!/a^{n+1}\cong X\oplus X[1]$.
\end{proof}
We now apply the preceding lemma to thick subcategories determined by support.
\begin{prop}\label{suppinv}
Let $(R,\m)$ be a noetherian local ring and let $\T$ be an $R$-linear triangulated category.
Suppose that $\m\End_{\T}(X)\subseteq\rad\End_{\T}(X)$ for every $X\in\T$.
Let $\X$ be a nonzero thick subcategory of $\T$ such that $\supp\X=\V(\ann_R\X)$ and $\X=\supp_{\T}^{-1}(\supp\X)$.
Then $\X=\T$.
\end{prop}
\begin{proof}
Set $I=\ann_R\X=(a_1,\ldots,a_n)$ and fix $X\in\T$.
By Remark \ref{rem_rlin}(3), we have $\supp(X/\!\!/(a_1^2,\ldots,a_n^2))\subseteq\supp X\cap\V(I)\subseteq\supp\X$.
Hence $X/\!\!/(a_1^2,\ldots,a_n^2)\in\X$.
Since $\X\ne0$, we have $I\subseteq\m$.
As $a_n\in I\subseteq\ann_R(X/\!\!/(a_1^2,\ldots,a_n^2))$ and $a_n\in\m$, our assumption and Lemma \ref{koszulrad} imply that $X/\!\!/(a_1^2,\ldots,a_{n-1}^2)$ is a direct summand of $X/\!\!/(a_1^2,\ldots,a_n^2)$ and hence belongs to $\X$.
Repeating this argument, we obtain $X\in\X$.
Consequently, we have $\X=\T$.
\end{proof}
For a subset $W$ of $\sing R$, set $\dsw{W}(R)=\supp_{\ds(R)}^{-1}(W)$.
The following theorem extends \cite[Theorem 7.1(2)(a)$\Rightarrow$(b)$\Rightarrow$(c)]{DT2015a} to the non-Gorenstein case via singularity categories.
It shows that no nonzero proper tame thick subcategory of $\ds(R)$ is strongly generated; see \cite[Definition 4.8]{MT2020} for the terminology.
\begin{thm}\label{tame}
Let $R$ be a noetherian local ring and let $W$ be a subset of $\sing R$.
If $\dsw{W}(R)\ne0$ and $\dim\dsw{W}(R)<\infty$, then $\dsw{W}(R)=\ds(R)$.
In particular, if $W$ is specialization-closed and $\dim\dsw{W}(R)<\infty$, then $W=\emptyset$ or $W=\sing R$.
\end{thm}
\begin{proof}
By \cite[Proposition 4.9(1)]{MT2020}, we have $\dsw{W}(R)=\supp_{\ds(R)}^{-1}(\supp\dsw{W}(R))$.
It follows from Remark \ref{rem_rlin}(1) that $\supp\dsw{W}(R)=\V(\ann_R\dsw{W}(R))$.
Hence Propositions \ref{raddsg} and \ref{suppinv} yield $\dsw{W}(R)=\ds(R)$.
The last assertion follows from the first one and the equality $\supp\dsw{W}(R)=W$ for a specialization-closed subset $W$ of $\sing R$; see \cite[Remark 4.2(1)]{MT2020}.
\end{proof}
For $M\in\mod R$, we denote by $\nf(M)$ the nonfree locus of $M$, namely the set of prime ideals $\p$ such that $M_\p$ is not free over $R_\p$.
For each integer $n\ge0$, set $W_n=\{\p\in\sing R\mid\dim R/\p\le n\}$.
When $R$ is Cohen--Macaulay, set $\cm_n(R)=\{M\in\cm(R)\mid\nf(M)\subseteq W_n\}$.
We also set $\dsw{n}(R)=\dsw{W_n}(R)$.
The following corollary recovers part (1) of \cite[Corollary 7.2]{DT2015a} and extends the forward implication in part (2) to arbitrary noetherian local rings.
\begin{cor}\label{dt2015}
Let $R$ be a noetherian local ring and let $n\ge0$ be an integer.
The following hold.
\begin{enumerate}[\rm(1)]
\item
\textup{(Dao--Takahashi)} Suppose that $R$ is Cohen--Macaulay.
If $\dim\cm_n(R)<\infty$, then $\dim\sing R\le n$.
\item
If $\dim\dsw{n}(R)<\infty$, then $\dim\sing R\le n$.
\end{enumerate}
\end{cor}
\begin{proof}
(2) We may assume that $R$ is singular.
Since $W_n$ is specialization-closed and contains the maximal ideal of $R$, Theorem \ref{tame} yields $W_n=\sing R$.
Hence $\dim\sing R\le n$.
(1) Since $\operatorname{SW}(\cm_n(R))=\dsw{n}(R)$, Lemma \ref{SW}(2) yields $\dim\dsw{n}(R)\le\dim\cm_n(R)<\infty$.
Thus the assertion follows from (2).
\end{proof}
\begin{cor}\label{locallydom}
Let $R$ be a noetherian local ring.
If $R_\p$ is dominant for every $\p\in\spec R$, then Questions \ref{q1} and \ref{q2}(\ref{q2_dim}) have affirmative answers.
\end{cor}
\begin{proof}
By \cite[Remark 10.11(3)(a)]{T2023}, every thick subcategory of $\ds(R)$ is of the form $\dsw{W}(R)$ for some specialization-closed subset $W$ of $\sing R$.
Hence Question \ref{q1} has an affirmative answer by Theorem \ref{tame}, and so does Question \ref{q2}(\ref{q2_dim}) by Proposition \ref{q1toq2}.
\end{proof}
In the rest of this section, we investigate Question \ref{q1} from the viewpoint of the local-global principle.
The following lemma follows from the proof of \cite[Lemma 5.6]{BIK2015} and \cite[Theorem 5.10]{BIK2015}.
\begin{lem}\label{localglobal}
Let $R$ be a commutative noetherian ring, let $\T$ be an essentially small $R$-linear triangulated category, and let $\X$ be a thick subcategory of $\T$.
The following hold.
\begin{enumerate}[\rm(1)]
\item
For every $\p\in\spec R$, the subcategory $\add_{\T_\p}\X_\p$ is a thick subcategory of $\T_\p$, and the canonical triangle functor $\X\to\add_{\T_\p}\X_\p$ is dense up to direct summands.
In particular, one has $\dim\add_{\T_\p}\X_\p\le\dim\X$.
\item
For every $X\in\T$, the following are equivalent.
\begin{enumerate}[\rm(a)]
\item
One has $X\in\X$.
\item
For every $\p\in\spec R$, one has $X_\p\in\add_{\T_\p}\X_\p$ .
\item
For every $\p\in\spec R$, one has $(X/\!\!/\p)_\p\in\add_{\T_\p}\X_\p$.
\end{enumerate}
\end{enumerate}
\end{lem}
The following proposition characterizes tame thick subcategories by testing for the residue field after localization at each prime in their support.
\begin{prop}\label{suppchar}
Let $R$ be a commutative noetherian ring and let $\X$ be a thick subcategory of $\ds(R)$.
The following are equivalent.
\begin{enumerate}[\rm(1)]
\item
One has $\X=\dsw{\supp\X}(R)$.
\item
One has $\kappa(\p)\in\add\X_\p$ for every $\p\in\supp\X$.
\end{enumerate}
If $R$ is local, $\X\ne0$ and $\dim\X<\infty$, then the above conditions are also equivalent to $\X=\ds(R)$.
\end{prop}
\begin{proof}
(1)$\Rightarrow$(2): For every $\p\in\supp\X$, it follows from \cite[Remark 4.2(1)]{MT2020} that $R/\p\in\supp_{\ds(R)}^{-1}(\supp\X)=\X$.
Hence we have $\kappa(\p)\in\X_\p\subseteq\add\X_\p$.
(2)$\Rightarrow$(1): Fix $X\in\dsw{\supp\X}(R)$.
For every $\p\in\supp\X$, we have $\supp(X_\p/\!\!/\p R_\p)\subseteq\V(\p R_\p)=\{\p R_\p\}$ by Remark \ref{rem_rlin}(3).
Hence $(X/\!\!/\p)_\p\cong X_\p/\!\!/\p R_\p\in\dsw{\{\p R_\p\}}(R_\p)=\thick_{\ds(R_\p)}\kappa(\p)\subseteq\add\X_\p$.
For every $\p\notin\supp\X$, we have $X_\p=0$ and hence $(X/\!\!/\p)_\p=0$.
Therefore Lemma \ref{localglobal}(2) yields $X\in\X$, and thus $\X=\dsw{\supp\X}(R)$.
The last assertion follows from Theorem \ref{tame}.
\end{proof}
If Question \ref{q1} has an affirmative answer at every point of the punctured spectrum, the following corollary gives an affirmative answer over $R$ for thick subcategories containing the residue field.
Note that it also gives an alternative proof of Corollary \ref{locallydom} by induction on the Krull dimension.
\begin{cor}\label{localglobal_q1}
Let $(R,\m,k)$ be a noetherian local ring and suppose that Question \ref{q1} has an affirmative answer for $R_\p$ for every $\p\in\spec R\setminus\{\m\}$.
Let $\X$ be a thick subcategory of $\ds(R)$ containing $k$.
If $\dim\X<\infty$, then $\X=\ds(R)$.
\end{cor}
\begin{proof}
We may assume that $R$ is singular.
For every $\p\in\supp\X\setminus\{\m\}$, Lemma \ref{localglobal}(1) yields $0\ne\add\X_\p$ and $\dim\add\X_\p\le\dim\X<\infty$.
Hence $\add\X_\p=\ds(R_\p)$ by assumption.
Since $k\in\X$, Proposition \ref{suppchar} yields $\X=\ds(R)$.
\end{proof}
\section{On the Dao--Takahashi conjecture}
In this section, we relate Conjecture \ref{conj_dt} to the depth inequality $(\mathbf{ldep})$ for Tor-independent modules.
Using idealization, we construct counterexamples to the conjecture, including one over a one-dimensional complete Gorenstein local ring with coefficient field $\CC$.
We first remark that Conjecture \ref{conj_dt} holds for dominant Cohen--Macaulay local rings.
We denote by $\c_\Phi(R)$ the full subcategory of $\mod R$ consisting of modules $M$ such that $\depth_{R_\p}M_\p\ge\depth R_\p$ for all $\p\in\Phi$.
\begin{prop}\label{dt_dom1}
Let $R$ be a commutative noetherian ring and let $\Phi\subseteq\spec R$.
Suppose that $R_\p$ is dominant for every $\p\in\Phi$.
Then every resolving subcategory $\X$ of $\mod R$ with $\radius\X<\infty$ is contained in $\c_\Phi(R)$.
\end{prop}
\begin{proof}
Suppose that $\X$ is not contained in $\c_\Phi(R)$.
Then there exist $M\in\X$ and $\p\in\Phi$ such that $s=\depth_{R_\p}M_\p<\depth R_\p=t$.
Note that $\add_{R_\p}\X_\p$ is a resolving subcategory of $\mod R_\p$ and that $\radius(\add_{R_\p}\X_\p)\le\radius\X<\infty$.
If $\pd_{R_\p}M_\p<\infty$, then $0<\pd_{R_\p}M_\p=t-s<\infty$, and hence $\radius(\add_{R_\p}\X_\p)=\infty$ by \cite[Proposition 4.9]{DT2014}, a contradiction.
Thus $\pd_{R_\p}M_\p=\infty$.
Since $R_\p$ is dominant, we have $\syz_{R_\p}^t\kappa(\p)\in\res_{R_\p}M_\p\subseteq\add_{R_\p}\X_\p$; see \cite[Corollary 10.8(6)$\Rightarrow$(3)]{T2023}.
It follows from \cite[Proposition 3.2]{T2021} that $\syz_{R_\p}^s\kappa(\p)\in\res_{R_\p}(M_\p\oplus\syz_{R_\p}^t\kappa(\p))\subseteq\add_{R_\p}\X_\p$.
Therefore, \cite[Proposition 3.2]{ST2021} yields $\dim R_\p\le s<t=\depth R_\p\le\dim R_\p$, a contradiction.
\end{proof}
Taking $\Phi=\{\m\}$ in Proposition \ref{dt_dom1}, we obtain the following affirmative answer to Conjecture \ref{conj_dt} for dominant Cohen--Macaulay local rings.
\begin{cor}
Let $R$ be a dominant Cohen--Macaulay local ring.
Then every resolving subcategory of $\mod R$ of finite radius is contained in $\cm(R)$.
\end{cor}
We next construct counterexamples to Conjecture \ref{conj_dt}.
The following lemma describes the finitely generated modules whose $\m$-torsion is annihilated by a fixed parameter.
\begin{lem}\label{dtlem}
Let $(R,\m)$ be a one-dimensional Cohen--Macaulay local ring and let $t\in\m$ be a parameter of $R$.
Set $\Y=\{Y\in\mod R\mid \ann_R\Gamma_{\m}(Y)\supseteq tR\}$ and $E=E_{R/tR}(R/\m)$.
Then the following hold.
\begin{enumerate}[\rm(1)]
\item
For $Y\in\mod R$, one has $Y\in\Y$ if and only if $(0:_Y t)=\Gamma_{\m}(Y)$.
\item
One has $\mod(R/tR)\subseteq\add(\syz_R(\mod(R/tR))\ast\add E)$.
\item
One has $\Y=\add(\cm(R)\ast\add E)$.
\end{enumerate}
\end{lem}
\begin{proof}
(1) Since $\sqrt{tR}=\m$, we have $\Gamma_t(Y)=\Gamma_{\m}(Y)$.
Thus $(0:_Y t)\subseteq\Gamma_{\m}(Y)$, with equality if and only if $t\Gamma_{\m}(Y)=0$.
(2) The assertion follows by taking an $E$-coresolution of $X\in\mod(R/tR)$, resolving $\mho X$ over $R$, and pulling back the quotient map onto $\mho X$ along the free cover.
(3) Let $Y\in\Y$.
By (1), we have $tY\cong Y/\Gamma_{\m}(Y)\in\cm(R)$.
Hence the exact sequence $0\to tY\to Y\to Y/tY\to0$ shows that $\Y\subseteq\cm(R)\ast\mod(R/tR)$.
Combining this inclusion with (2), we obtain $\Y\subseteq\add(\cm(R)\ast\add E)$.
The reverse inclusion is clear.
\end{proof}
The following proposition follows from Lemma \ref{dtlem} and \cite[Lemma 4.2]{DT2014}.
It characterizes the resolving subcategories that give counterexamples to the Dao--Takahashi conjecture in terms of the annihilator of the $\m$-torsion submodules.
For a subcategory $\X$ of $\mod R$, we set $\ann_R\Gamma_{\m}(\X)=\bigcap_{X\in\X}\ann_R\Gamma_{\m}(X)$.
\begin{prop}\label{annggam}
Let $(R,\m)$ be a one-dimensional Cohen--Macaulay local ring with $\radius\cm(R)<\infty$, and let $\X$ be a subcategory of $\mod R$.
Then the following hold.
\begin{enumerate}[\rm(1)]
\item
One has $\X\subseteq\cm(R)$ if and only if $\ann_R\Gamma_{\m}(\X)=R$.
\item
One has $\radius\X<\infty$ if and only if $\height(\ann_R\Gamma_{\m}(\X))\ge1$.
\end{enumerate}
In particular, a resolving subcategory $\X$ of $\mod R$ gives a counterexample to Conjecture \ref{conj_dt} if and only if $\ann_R\Gamma_{\m}(\X)$ is $\m$-primary.
\end{prop}
\begin{proof}
(1) A module $X\in\mod R$ belongs to $\cm(R)$ if and only if $\Gamma_{\m}(X)=0$.
Thus $\X\subseteq\cm(R)$ if and only if $\ann_R\Gamma_{\m}(\X)=R$.
(2) Suppose that $\X\subseteq[G]_n$ for some $G\in\mod R$ and $n\ge1$.
Since $\Gamma_{\m}(R)=0$, \cite[Lemma 4.2]{DT2014} gives $(\ann_R\Gamma_{\m}(G))^n\subseteq\ann_R\Gamma_{\m}(\X)$.
As $\Gamma_{\m}(G)$ has finite length, we have $\height(\ann_R\Gamma_{\m}(\X))\ge1$.
Conversely, if $\height(\ann_R\Gamma_{\m}(\X))\ge1$, then $\ann_R\Gamma_{\m}(\X)$ contains a parameter $t$ of $R$.
By Lemma \ref{dtlem}(3), we have $\X\subseteq\add(\cm(R)\ast\add E)$, where $E=E_{R/tR}(R/\m)$.
Taking $G\in\mod R$ and $n\ge1$ such that $\cm(R)\subseteq[G]_n$, we obtain $\X\subseteq[G\oplus E]_{n+1}$.
The last assertion follows from (1) and (2).
\end{proof}
We now use idealization to construct resolving subcategories that give counterexamples to Conjecture \ref{conj_dt}.
\begin{prop}\label{dt_idealization}
Let $(S,\n)$ be a one-dimensional Cohen--Macaulay local ring and let $W$ be a nonzero $S$-module of finite length.
Let $R=S\ltimes\syz_SW$ be the idealization of $S$ by $\syz_SW$ and set $\X=\{X\in\mod R\mid X\Lotimes_RS\in\cm(S)\}$.
Then the following hold.
\begin{enumerate}[\rm(1)]
\item
The ring $R$ is a one-dimensional Cohen--Macaulay local ring and $\X$ is a resolving subcategory of $\mod R$.
\item
Let $\m$ be the maximal ideal of $R$.
For every $X\in\mod R$ with $X\otimes_RS\in\cm(S)$ and $\Tor_1^R(X,S)=0$, one has $\Gamma_{\m}(X)\cong\Tor_1^S(X\otimes_RS,W)$ as $R$-modules.
Moreover, one has $\radius\X\le\radius\cm(R)+1$.
\item
One has $\X\otimes_RS=\{U\in\cm(S)\mid\Tor_{\ge2}^S(U,W)=0\}$ in $\mod S$.
In particular, $\X\nsubseteq\cm(R)$ if and only if there exists $U\in\cm(S)$ with $\Tor_1^S(U,W)\ne0$ and $\Tor_{\ge2}^S(U,W)=0$.
\end{enumerate}
\end{prop}
\begin{proof}
We regard each $S$-module as an $R$-module via the canonical projection $R\to S$.
(1) It is clear that $R$ is a one-dimensional Cohen--Macaulay local ring.
Note that $X\Lotimes_RS\in\cm(S)$ if and only if $\Tor_{>0}^R(X,S)=0$ and $\Gamma_{\n}(X\otimes_RS)=0$.
Set $\Y=\{X\in\mod R\mid\Tor_{>0}^R(X,S)=0\}$.
Then $\Y$ is a resolving subcategory of $\mod R$ and the functor $-\otimes_RS\colon\Y\to\mod S$ is exact.
Hence $\X$ is a torsion-free class in $\Y$ containing $R$, and thus a resolving subcategory of $\mod R$.
(2) Let $X\in\mod R$ with $X\otimes_RS\in\cm(S)$ and $\Tor_1^R(X,S)=0$.
Consider the exact sequences
\[
0\to\syz_SW\to S^{\oplus a}\to W\to0,
\qquad
0\to\syz_SW\to R\to S\to0
\]
of $R$-modules.
Applying $(X\otimes_RS)\otimes_S-$ to the first sequence and $X\otimes_R-$ to the second, we obtain exact sequences
\[
\begin{aligned}
0&\to\Tor_1^S(X\otimes_RS,W)\to X\otimes_R\syz_SW
\to(X\otimes_RS)^{\oplus a},\\
0&\to X\otimes_R\syz_SW\to X\to X\otimes_RS\to0
\end{aligned}
\]
in $\mod R$.
Since $W$ has finite length and $\Gamma_{\m}(X\otimes_RS)=0$, applying $\Gamma_{\m}(-)$ to these sequences yields $\Tor_1^S(X\otimes_RS,W)\cong\Gamma_{\m}(X\otimes_R\syz_SW)\cong\Gamma_{\m}(X)$.
Take a parameter $t$ of $S$ with $tW=0$.
Then $t$ is a parameter of $R$ and $t\in\ann_R\Tor_1^S(\X\otimes_RS,W)=\ann_R\Gamma_{\m}(\X)$.
Hence Lemma \ref{dtlem}(3) yields $\X\subseteq\add(\cm(R)\ast\add E)$, where $E=E_{R/tR}(R/\m)$.
Thus $\radius\X\le\radius\cm(R)+1$.
(3) Let $X\in\X$.
Since $(X\Lotimes_RS)\Lotimes_S\syz_SW\simeq X\Lotimes_R\syz_SW$, one has $\Tor_{i+1}^R(X,S)\cong\Tor_i^R(X,\syz_SW)\cong\Tor_i^S(X\otimes_RS,\syz_SW)\cong\Tor_{i+1}^S(X\otimes_RS,W)$ for every $i>0$.
Thus the inclusion $\subseteq$ follows.
Conversely, let $U\in\cm(S)$ with $\Tor_{\ge2}^S(U,W)=0$.
Note that $\Tor_i^S(U,R)\cong\Tor_i^S(U,\syz_SW)\cong\Tor_{i+1}^S(U,W)=0$ for every $i>0$.
Hence $(U\otimes_SR)\Lotimes_RS\simeq(U\Lotimes_SR)\Lotimes_RS\simeq U\in\cm(S)$, where we regard $R$ as an $S$-$R$-bimodule via the canonical inclusion $S\to R$ and use the fact that the composite $S\to R\to S$ is the identity.
Thus $U\otimes_SR\in\X$ and $(U\otimes_SR)\otimes_RS\cong U$, which shows the reverse inclusion.
The last assertion follows from (2).
\end{proof}
Following Kimura--Lyle--Soto Levins \cite[Definition 2.7(1)(2)]{KLS2025}, we say that a local ring $R$ satisfies $(\mathbf{ldep})$ (resp. $(\mathbf{rdep})$) if $\depth_R(M\otimes_RN)+\depth R\ge\depth_RM+\depth_RN$ (resp. $\le\depth_RM+\depth_RN$) for all nonzero $M,N\in\mod R$ with $\Tor_{>0}^R(M,N)=0$.
\begin{cor}\label{dt_ldep}
Let $(S,\n)$ be a one-dimensional Cohen--Macaulay local ring and let $t$ be a parameter of $S$.
Then the following are equivalent.
\begin{enumerate}[\rm(1)]
\item
The ring $S$ does not satisfy $(\mathbf{ldep})$.
\item
There exists a nonzero $W\in\mod(S/tS)$ such that $\X\nsubseteq\cm(R)$, where $R=S\ltimes\syz_SW$ and $\X=\{X\in\mod R\mid X\Lotimes_RS\in\cm(S)\}$.
\end{enumerate}
Moreover, in the situation of (2), $R$ does not satisfy $(\mathbf{rdep})$.
If, in addition, $S$ is excellent and admits a canonical module, then $\X$ is a resolving subcategory of $\mod R$ of finite radius that is not contained in $\cm(R)$.
\end{cor}
\begin{proof}
Since $\dim S=1$, the condition (1) is equivalent to the existence of $M,N\in\cm(S)$ with $\Tor_{>0}^S(M,N)=0$ and $M\otimes_SN\notin\cm(S)$.
(1)$\Rightarrow$(2): Take such $M,N$ and set $W=N/tN$.
The exact sequence $0\to N\xrightarrow{t}N\to W\to0$ yields $\Tor_1^S(M,W)\cong(0:_{M\otimes_SN}t)\ne0$ and $\Tor_{\ge2}^S(M,W)=0$.
Thus (2) follows from Proposition \ref{dt_idealization}(3).
(2)$\Rightarrow$(1): By Proposition \ref{dt_idealization}(3) and the proof of Proposition \ref{dt_idealization}(2), there exists $U\in\cm(S)$ with $\Tor_{>0}^S(U,\syz_SW)=0$ and $\Gamma_{\n}(U\otimes_S\syz_SW)\cong\Tor_1^S(U,W)\ne0$.
Thus (1) follows by taking $M=U$ and $N=\syz_SW$.
Moreover, taking $X\in\X\setminus\cm(R)$, we have $\Tor_{>0}^R(X,S)=0$ and $\depth_R(X\otimes_RS)+\depth R=2>1=\depth_RX+\depth_RS$.
Hence $R$ does not satisfy $(\mathbf{rdep})$.
Finally, if $S$ is excellent and admits a canonical module, then so does $R$.
Hence $\radius\cm(R)<\infty$ by Remark \ref{rem_ball}(3).
Thus the assertion follows from Proposition \ref{dt_idealization}(1)(2).
\end{proof}
To obtain a Gorenstein counterexample, we now consider an idealization by a canonical ideal.
For $M,N\in\mod R$, set $b_R(M,N)=\sup\{i\ge0\mid\Ext_R^i(M,N)\ne0\}$.
\begin{cor}\label{dt_can}
Let $S$ be a one-dimensional Cohen--Macaulay local ring with a canonical ideal $\omega_S\subsetneq S$.
Set $R=S\ltimes\omega_S$ and $\X=\{X\in\mod R\mid X\Lotimes_RS\in\cm(S)\}$.
Then the following hold.
\begin{enumerate}[\rm(1)]
\item
The ring $R$ is a one-dimensional Gorenstein local ring and $\X$ is a resolving subcategory of $\mod R$ with $\radius\X\le\radius\cm(R)+1$.
\item
One has $\X\nsubseteq\cm(R)$ if and only if there exists $U\in\cm(S)$ with $0<b_S(U,S)<\infty$.
\end{enumerate}
\end{cor}
\begin{proof}
(1) Set $W=S/\omega_S$.
Since $W$ is an artinian Gorenstein ring and $R=S\ltimes\syz_SW$, the assertion follows from Reiten's theorem \cite{Reiten1972} and Proposition \ref{dt_idealization}.
(2) For the ``if'' part, it suffices to consider the case where $b_S(U,S)=1$.
Set $(-)^{\vee}=\hom_W(-,W)$ and let $U\in\cm(S)$.
It follows from the exact sequence $0\to\omega_S\to S\to W\to0$ and the isomorphism $\Rhom_S(U,W)\simeq(U\Lotimes_SW)^{\vee}$ that $\Ext_S^i(U,S)\cong\Ext_S^i(U,W)\cong\Tor_i^S(U,W)^{\vee}$ for every $i>0$.
Hence Proposition \ref{dt_idealization}(3) shows that $\X\nsubseteq\cm(R)$ if and only if there exists $U\in\cm(S)$ with $\Ext_S^1(U,W)\ne0$ and $\Ext_S^{\ge2}(U,W)=0$, or equivalently, $b_S(U,S)=1$.
\end{proof}
\begin{ex}\label{dt_js}
Let $A=A_\alpha$ be the artinian Gorenstein local ring in \cite[Section 2]{JS2004} with $k=\CC$ and $\alpha=2$.
Let $M$ and $T_1=A/(x_1-x_2,x_1-2x_3,x_1-x_4,x_5)$ be the $A$-modules in \cite[Sections 2 and 3]{JS2004}, respectively.
\begin{enumerate}[\rm(1)]
\item
The ring $A[\![x]\!]$ does not satisfy $(\mathbf{ldep})$ by \cite[Example 4.8(2)]{KLS2025}.
Hence Corollary \ref{dt_ldep} yields a nonzero $W\in\mod A$ such that $S=A[\![x]\!]\ltimes\syz_{A[\![x]\!]}W$ admits a resolving subcategory of finite radius that is not contained in $\cm(S)$.
Note that one can take $W=T_1$ by Proposition \ref{dt_idealization}(3) and \cite[Proposition 3.1(a)]{JS2004}.
\item
Regard $T_1$ as an $A[\![x]\!]$-module via the canonical surjection $A[\![x]\!]\to A$ and set $S=A[\![x]\!]\ltimes\syz_{A[\![x]\!]}T_1$.
Note that $S$ is a one-dimensional complete Cohen--Macaulay local ring.
Since $\syz_{A[\![x]\!]}T_1$ is an $\m_{A[\![x]\!]}$-primary ideal, the ring $S_{\p\ltimes\syz_{A[\![x]\!]}T_1}\cong A[\![x]\!]_{\p}[z]/(z^2)$ is Gorenstein for every $\p\in\spec A[\![x]\!]\setminus\{\m_{A[\![x]\!]}\}$.
Hence $S$ is generically Gorenstein and thus admits a canonical ideal $\omega_S$.
Set $R=S\ltimes\omega_S$.
Then $R$ is a one-dimensional complete Gorenstein local ring.
We show that the subcategory $\X$ in Corollary \ref{dt_can} gives a counterexample to the Dao--Takahashi conjecture.
By the construction of $S$, we have an exact sequence
\begin{equation}\label{dt_js_seq}
0\to S\to A[\![x]\!]^{\oplus2}\to T_1\to0
\end{equation}
of $A[\![x]\!]$-modules.
Since $A[\![x]\!]^{\oplus2}$ is a flat $A$-module, it follows from \eqref{dt_js_seq} and \cite[Proposition 3.1(a)]{JS2004} that $\Tor_i^A(M,S)\cong\Tor_{i+1}^A(M,T_1)=0$ for every $i>0$.
Set $U=\syz_S(M\otimes_AS)\in\cm(S)$.
Since $\Rhom_S(M\otimes_AS,S)\simeq\Rhom_S(M\Lotimes_AS,S)\simeq\Rhom_A(M,S)$ and $A[\![x]\!]^{\oplus2}$ is an injective $A$-module, it follows from \eqref{dt_js_seq} that $\Ext_S^i(U,S)\cong\Ext_S^{i+1}(M\otimes_AS,S)\cong\Ext_A^{i+1}(M,S)\cong\Ext_A^i(M,T_1)$ for every $i>0$.
Thus $b_S(U,S)=1$ by \cite[Proposition 3.1(b)]{JS2004}.
Hence Corollary \ref{dt_can} and Remark \ref{rem_ball}(3) show that $R$ is Gorenstein and $\X$ is a resolving subcategory of $\mod R$ of finite radius such that $\X\nsubseteq\cm(R)$.
\end{enumerate}
\end{ex}
Example \ref{dt_js}(2) gives the following consequence.
\begin{cor}\label{count_dt}
There exist a one-dimensional complete Gorenstein local ring $R$ with coefficient field $\CC$ and a resolving subcategory $\X$ of $\mod R$ with $\radius\X<\infty$ and $\X\nsubseteq\cm(R)$.
In particular, Conjecture \ref{conj_dt} fails.
\end{cor}
\begin{rem}\label{rmk_tr}
Following \cite{KLOT}, we say that a local ring $R$ satisfies $(\mathbf{tr})$ if every $M\in\mod R$ with $\Ext_R^{>0}(M,R)=0$ is totally reflexive.
In Example \ref{dt_js}(2), the ring $S$ is complete and generically Gorenstein but does not satisfy $(\mathbf{tr})$.
Indeed, we have seen that $U=\syz_S(M\otimes_A S)\in\cm(S)$ satisfies $b_S(U,S)=1$.
Hence $\Ext_S^{>0}(\syz_S U,S)=0$.
If $S$ satisfied $(\mathbf{tr})$, then $\syz_S U$ would be totally reflexive, so that $\operatorname{G-dim}_S U=\depth S-\depth_S U=0$, contradicting $\Ext_S^1(U,S)\ne0$.
It follows from \cite[Theorem 1.4]{KLOT} that $S$ does not satisfy $(\mathbf{tac})$ in the sense of \cite{KLOT}.
Thus Yoshino's assertion in \cite[Theorem 1.1]{Yoshino2022} fails even for one-dimensional complete local rings.
Hence, this gives an affirmative answer to the existence question raised by Lyle in \cite[Remark 2.5]{Lyle2026}.
\end{rem}
We conclude this section by returning to Question \ref{q2}(\ref{q2_dim}).
\begin{ex}\label{ex_res_omega}
Let $k=\CC$.
Each of the following rings $R$ is a complete non-Gorenstein Cohen--Macaulay local ring.
Let $\omega$ be its canonical module. 
We show that $\add R\subsetneq\res_R\omega\subsetneq\cm(R)$.
\begin{enumerate}[\rm(1)]
\item
Let $R=k[\![y,u,v,w]\!]/(y^2,u^2-yv,v^2-yw,uv,uw,vw,w^2)$.
Then $R$ is an artinian local ring of length $8$.
The ring $R$ is module-finite over $A=k[\![y]\!]/(y^2)$, with $A$-module decomposition $R=A\oplus Au\oplus Av\oplus Aw$.
\item
Let $R=k[\![t^{10},t^{15},t^{16},t^{17},t^{19},t^{23}]\!]$.
Then $R$ is a one-dimensional complete local domain.
The corresponding numerical semigroup decomposes as $\langle 10,15,16,17,19,23\rangle =\bigsqcup_{b\in\{0,16,17,19,23\}}(b+\langle 10,15\rangle)$.
Indeed, $0,16,17,19,23$ are distinct modulo $5$, and the sum of any two of them belongs to the right-hand side.
Thus, for $A=k[\![t^{10},t^{15}]\!]\cong k[\![x,y]\!]/(y^2-x^3)$, we obtain the $A$-module decomposition $R=A\oplus At^{16}\oplus At^{17}\oplus At^{19}\oplus At^{23}$.
\end{enumerate}
In both cases, we have $\add R\subsetneq\res_R\omega\subseteq\cm(R)$.
To see that the second inclusion is strict, note that $R$ is finite free over the nonregular hypersurface $A$.
As $A$ is Gorenstein and $\dim A=\dim R$, we have $\omega\cong\hom_A(R,A)$, which is free over $A$.
The $R$-modules that are free over $A$ form a resolving subcategory of $\mod R$.
Thus every module in $\res_R\omega$ is free over $A$.
Since $A$ is not regular, we have $\pd_A\syz_R^i k=\infty$ for all $i\ge0$.
Hence we obtain $\syz_R^{\dim R}k\in\cm(R)\setminus\res_R\omega$.

Neither ring is dominant or a complete intersection.
It would be interesting to determine whether $\res_R\omega$ has finite dimension in either case.
\end{ex}
\begin{ac}
The author would like to thank his supervisor Ryo Takahashi for valuable comments.
The author was partly supported by JSPS KAKENHI Grant Number JP25KJ1386.
The author used OpenAI's ChatGPT to help prepare and proofread the manuscript and to help find Examples \ref{dt_js} and \ref{ex_res_omega}.
The author independently checked all arguments and is fully responsible for the content of this paper.
\end{ac}


\begin{thebibliography}{99}
\bibitem{AIOT2019}
{\sc T. Araya; K.-i. Iima; M. Ono; R. Takahashi}, Generation in singularity categories of hypersurfaces of countable representation type, {\em Arch. Math. (Basel)} {\bf 113} (2019), no. 6, 603--615.
\bibitem{AB}
{\sc M. Auslander; M. Bridger}, Stable module theory, {\em Mem. Amer. Math. Soc.} No. {\bf 94} (1969).
\bibitem{AB1989}
{\sc M. Auslander; R.-O. Buchweitz}, The homological theory of maximal Cohen--Macaulay approximations, {\em M\'em. Soc. Math. France (N.S.)} No. {\bf 38} (1989), 5--37.
\bibitem{AGP1997}
{\sc L. L. Avramov; V. N. Gasharov; I. V. Peeva}, Complete intersection dimension, {\em Publ. Math. Inst. Hautes \'Etudes Sci.} No. {\bf 86} (1997), 67--114.
\bibitem{BSTT}
{\sc A. Bahlekeh; S. Salarian; R. Takahashi; Z. Toosi}, Spanier--Whitehead categories of resolving subcategories and comparison with singularity categories, {\em Algebr. Represent. Theory} {\bf 25} (2022), no. 3, 595--613.
\bibitem{BIK2015}
{\sc D. Benson; S. B. Iyengar; H. Krause}, A local-global principle for small triangulated categories, {\em Math. Proc. Cambridge Philos. Soc.} {\bf 158} (2015), no. 3, 451--476.
\bibitem{Bergh2007}
{\sc P. A. Bergh}, Modules with reducible complexity, {\em J. Algebra} {\bf 310} (2007), no. 1, 132--147.
\bibitem{BV}
{\sc A. Bondal; M. Van den Bergh}, Generators and representability of functors in commutative and noncommutative geometry, {\em Mosc. Math. J.} {\bf 3} (2003), no. 1, 1--36, 258.
\bibitem{B}
{\sc R.-O. Buchweitz}, Maximal Cohen--Macaulay modules and Tate cohomology, with appendices and an introduction by L. L. Avramov, B. Briggs, S. B. Iyengar and J. C. Letz, Math. Surveys Monogr. {\bf 262}, {\em American Mathematical Society, Providence, RI}, 2021.
\bibitem{Chen2025}
{\sc X.-W. Chen}, The singularity category via the stabilization, preprint (2025), {\tt arXiv:2511.15387v1}.
\bibitem{CJ2015}
{\sc L. W. Christensen; D. A. Jorgensen}, Vanishing of Tate homology and depth formulas over local rings, {\em J. Pure Appl. Algebra} {\bf 219} (2015), no. 3, 464--481.
\bibitem{DT2014}
{\sc H. Dao; R. Takahashi}, The radius of a subcategory of modules, {\em Algebra Number Theory} {\bf 8} (2014), no. 1, 141--172.
\bibitem{DT2015a}
{\sc H. Dao; R. Takahashi}, The dimension of a subcategory of modules, {\em Forum Math. Sigma} {\bf 3} (2015), e19, 31 pp.
\bibitem{DKLO2025}
{\sc S. Dey; K. Kimura; J. Liu; Y. Otake}, On local rings of finite syzygy representation type, preprint (2025), {\tt arXiv:2507.17097v2}.
\bibitem{DLT2025}
{\sc S. Dey; P. Lank; R. Takahashi}, Strong generation for module categories, {\em J. Pure Appl. Algebra} {\bf 229} (2025), no. 10, Paper No. 108070, 16 pp.
\bibitem{DLMO2026}
{\sc S. Dey; J. Liu; Y. Mifune; Y. Otake}, Generation of singularity categories and infinite injective dimension locus via annihilation of cohomologies, {\em Canad. J. Math.}, First View (2026), 1--36.
\bibitem{DeT2022}
{\sc S. Dey; R. Takahashi}, Comparisons between annihilators of Tor and Ext, {\em Acta Math. Vietnam.} {\bf 47} (2022), no. 1, 123--139.
\bibitem{EL2018}
{\sc A. D. Elagin; V. A. Lunts}, Regular subcategories in bounded derived categories of affine schemes, {\em Sb. Math.} {\bf 209} (2018), no. 12, 1756--1782.
\bibitem{He2019}
{\sc J. He}, Extensions of covariantly finite subcategories revisited, {\em Czechoslovak Math. J.} {\bf 69} (2019), no. 2, 403--415.
\bibitem{HW1994}
{\sc C. Huneke; R. Wiegand}, Tensor products of modules and the rigidity of Tor, {\em Math. Ann.} {\bf 299} (1994), 449--476.
\bibitem{IT2016}
{\sc S. B. Iyengar; R. Takahashi}, Annihilation of cohomology and strong generation of module categories, {\em Int. Math. Res. Not. IMRN} (2016), no. 2, 499--535.
\bibitem{JS2004}
{\sc D. A. Jorgensen; L. M. \cedilla{S}ega}, Nonvanishing cohomology and classes of Gorenstein rings, {\em Adv. Math.} {\bf 188} (2004), no. 2, 470--490.
\bibitem{K2026}
{\hbadness=3701\relax
{\sc K. Kimura}, Thick subcategories over weakly symmetric algebras with radical cube zero, preprint (2026), {\tt arXiv:2609.05781v1}.\par}
\bibitem{KLOT}
{\sc K. Kimura; J. Lyle; Y. Otake; R. Takahashi}, On the vanishing of Ext modules over a local unique factorization domain with an isolated singularity, preprint (2023), {\tt arXiv:2310.16599v2}.
\bibitem{KLS2025}
{\sc K. Kimura; J. Lyle; A. J. Soto Levins}, On the depth of tensor products over Cohen--Macaulay rings, preprint (2025), {\tt arXiv:2505.00441v1}.
\bibitem{KM2026}
{\sc T. Kobayashi; Y. Mifune}, Uniform dominance of Golod local rings, preprint (2026), {\tt arXiv:2611.28910v1}.
\bibitem{KT2026}
{\sc T. Kobayashi; R. Takahashi}, On the ubiquity of uniformly dominant local rings, preprint (2026), {\tt arXiv:2603.10810v1}.
\bibitem{LO2025}
{\sc P. Lank; N. Olander}, Approximation by perfect complexes detects Rouquier dimension, {\em Mosc. Math. J.} {\bf 25} (2025), no. 1, 13--31.
\bibitem{Liu}
{\sc J. Liu}, Annihilators and dimensions of the singularity category, {\em Nagoya Math. J.} {\bf 250} (2023), 533--548.
\bibitem{Lyle2026}
{\sc J. Lyle}, On the totally acyclic condition and the Auslander--Reiten conjecture, preprint (2026), {\tt arXiv:2610.00022v1}.
\bibitem{MT2020}
{\sc H. Matsui; R. Takahashi}, Construction of spectra of triangulated categories and applications to commutative rings, {\em J. Math. Soc. Japan} {\bf 72} (2020), no. 4, 1283--1307.
\bibitem{Mat}
{\sc H. Matsumura}, Commutative ring theory, Cambridge Stud. Adv. Math. {\bf 8}, Cambridge University Press, Cambridge, 1986.
\bibitem{M1}
{\sc Y. Mifune}, On the finiteness of radii of resolving subcategories, {\em Arch. Math. (Basel)} {\bf 122} (2024), no. 4, 391--404.
\bibitem{M2}
{\sc Y. Mifune}, A generalization of the dimension and radius of a subcategory of modules and its applications, {\em Rend. Sem. Mat. Univ. Padova} {\bf 155} (2026), 165--179.
\bibitem{MT2026}
{\sc Y. Mifune; G. Tanigawa}, Contravariantly finite resolving subcategories over commutative local rings are trivial ones, preprint (2026), {\tt arXiv:2608.25626v2}.
\bibitem{OS2012}
{\sc S. Oppermann; J. \v{S}\v{t}ov\'{\i}\v{c}ek}, Generating the bounded derived category and perfect ghosts, {\em Bull. Lond. Math. Soc.} {\bf 44} (2012), no. 2, 285--298.
\bibitem{Reiten1972}
{\sc I. Reiten}, The converse to a theorem of Sharp on Gorenstein modules, {\em Proc. Amer. Math. Soc.} {\bf 32} (1972), no. 2, 417--420.
\bibitem{Rou}
{\sc R. Rouquier}, Dimensions of triangulated categories, {\em J. K-Theory} {\bf 1} (2008), no. 2, 193--256.
\bibitem{ST2021}
{\sc A. Sadeghi; R. Takahashi}, Resolving subcategories closed under certain operations and a conjecture of Dao and Takahashi, {\em Michigan Math. J.} {\bf 70} (2021), no. 2, 341--367.
\bibitem{ShimT2020}
{\sc K. Shimada; R. Takahashi}, On the radius of the category of extensions of matrix factorizations, {\em J. Algebra} {\bf 546} (2020), 566--579.
\bibitem{SS2015}
{\sc J. Steen; G. Stevenson}, Strong generators in tensor triangulated categories, {\em Bull. Lond. Math. Soc.} {\bf 47} (2015), no. 4, 607--616.
\bibitem{T2011}
{\sc R. Takahashi}, Contravariantly finite resolving subcategories over commutative rings, {\em Amer. J. Math.} {\bf 133} (2011), no. 2, 417--436.
\bibitem{T2021}
{\sc R. Takahashi}, Classification of dominant resolving subcategories by moderate functions, {\em Illinois J. Math.} {\bf 65} (2021), no. 3, 597--618.
\bibitem{T2023}
{\sc R. Takahashi}, Dominant local rings and subcategory classification, {\em Int. Math. Res. Not. IMRN} (2023), no. 9, 7259--7318.
\bibitem{T2026}
{\sc R. Takahashi}, Uniformly dominant local rings and Orlov spectra of singularity categories, {\em Math. Z.} {\bf 312} (2026), no. 4, Paper No. 117, 27 pp.
\bibitem{Yoshino2022}
{\sc Y. Yoshino}, Homotopy categories of unbounded complexes of projective modules, {\em J. Lond. Math. Soc.} (2) {\bf 105} (2022), no. 1, 100--153.
\end{thebibliography}
\end{document}